\documentclass[reqno]{amsart}
\usepackage{amsmath}%
\usepackage{amsfonts}%
\usepackage{amssymb}%
\usepackage{lscape}%
\usepackage[matrix,arrow,curve]{xy}%
\usepackage{graphicx}
\usepackage{tabularx}
\usepackage{cite}
\usepackage{url}
\usepackage{cmap}

\usepackage{tikz-cd}

\numberwithin{equation}{section}

\theoremstyle{plain}

\newtheorem{proposition}{Proposition}[section]
\newtheorem{lemma}{Lemma}[section]

\theoremstyle{definition}

\def\Z{\mathbb{Z}}
\def\R{\mathbb{R}}

\def\cA{\mathcal{A}}
\def\cB{\mathcal{B}}
\def\cS{\mathcal{S}}
\def\cH{\mathcal{H}}
\def\cE{\mathcal{E}}
\def\wt{\widetilde}

\def\reg{{\mathrm{reg}}}
\def\freg{f^\reg}
\def\irr{{\mathrm{irr}}}
\def\firr{f^\irr}
\def\Area{\operatorname{Area}}

\def\comp{{\mathrm{cmp}}}

\def\xmin{x_{\min}}
\def\xmax{x_{\max}}
\def\Hreg{\cH_\reg}
\def\Breg{\cB_\reg}

\def\PC{\mathcal{PC}}

\def\ub{\mathfrak{ub}}
\def\lb{\mathfrak{lb}}

\let\ph=\varphi
\let\wt=\widetilde

\let\remI=1
\let\remII=2
\let\remIII=3

\begin{document}

\author{S.\,Yu.~Orevkov}
\address{IMT, l'universit\'e de Toulouse, Toulouse, France; Steklov Math. Inst., Moscow, Russia.}

\title{Counting regular lattice triangulations}

\maketitle

\begin{abstract}
A triangulation $T$ of a convex polygon $P$ is called {\it regular} if there exists a
convex function on $P$ whose linearity domains are 2-simplices of $T$.
We propose a recursive algorithm to compute the number of regular primitive lattice triangulations
(i.e.~with vertices in $\Z^2$ and 2-faces of the minimal area) of polygons contained in a strip $[0,m]\times\mathbb R$
without generating all of them.
A preliminary (rather inefficient) implementation % of this algorithm 
for $m=3$ allowed us to compute this number for a $3\times 12$ rectangle, which
is of order $10^{21}$.
\end{abstract}

%%%%%%%%%%%%%%%%%%%%%%%%%%%%%%%%%%%%%%%%%%%%%%%%%%%%%%%%%%%%%%%
%%%%%%%%%%%%%%%%%%%%%%%%%%%%%%%%%%%%%%%%%%%%%%%%%%%%%%%%%%%%%%%
%%%%%%%%%%%%%%%%%%%%%%%%%%%%%%%%%%%%%%%%%%%%%%%%%%%%%%%%%%%%%%%
%%%%%%%%%%%%%%%%%%%%%%%%%%%%%%%%%%%%%%%%%%%%%%%%%%%%%%%%%%%%%%%
%%%%%%%%%%%%%%%%%%%%%%%%%%%%%%%%%%%%%%%%%%%%%%%%%%%%%%%%%%%%%%%
%%%%%%%%%%%%%%%%%%%%%%%%%%%%%%%%%%%%%%%%%%%%%%%%%%%%%%%%%%%%%%%
%%%%%%%%%%%%%%%%%%%%%%%%%%%%%%%%%%%%%%%%%%%%%%%%%%%%%%%%%%%%%%%
%%%%%%%%%%%%%%%%%%%%%%%%%%%%%%%%%%%%%%%%%%%%%%%%%%%%%%%%%%%%%%%
%%%%%%%%%%%%%%%%%%%%%%%%%%%%%%%%%%%%%%%%%%%%%%%%%%%%%%%%%%%%%%%
%%%%%%%%%%%%%%%%%%%%%%%%%%%%%%%%%%%%%%%%%%%%%%%%%%%%%%%%%%%%%%%
%%%%%%%%%%%%%%%%%%%%%%%%%%%%%%%%%%%%%%%%%%%%%%%%%%%%%%%%%%%%%%%

\section{Introduction}\label{sect.intro}

Let $P\subset\R^2$ be a convex polygon in $\R^2$. A triangulation $T$ of $P$
is called {\it regular} if there exists a
convex piecewise linear function on $P$ whose linearity domains are the 2-simplices
of $T$. If $P$ is not convex, its triangulation $T$ is called regular if it extends to
a regular triangulation of the convex hull of $P$.
If all vertices of $T$ are integral points, $T$ is called {\it lattice triangulation}.
It is called {\it primitive} (in \cite{refKZ} {\it unimodular}, in \cite{refJHEP} {\it fine})
if all the 2-simplices have minimal possible area.
We normalize the area so that the area of a primitive lattice triangle is $1$.
Regular lattice triangulations naturally appear in the toric geometry.

Denote the number of all (resp. regular, irregular) primitive lattice triangulations of a polygon $P$
by $f(P)$ (resp. $\freg(P)$, $\firr(P)$).
Denote the $m\times n$ rectangle by $P_{m,n}$.
It is known that $\freg(P_{1,n})=f(P_{1,n})=\binom{2n}{n}$ and $\freg(P_{2,n})=f(P_{2,n})$ (see \cite{refKZ}).
The numbers $f(P_{m,n})$, $m<n$, for small $m$ can be computed rather fast. There are algorithms polynomial
in $n$ though exponential in $m$ (see Section~\ref{sect.f}). 
%%%%
However, for polygons $P$ of lattice width greater than 2,
we did not find in the literature any algorithm which counts regular lattice triangulations without
generating all of them.

\vbox{%
\def\TabRow#1#2#3#4{
  \hbox{\hbox to 9mm{\hfill #1}
  \hbox to 52mm{\hfill #2}
  \hbox to 48mm{\hfill #3}
  \hbox to 22mm{\hfill #4}}
}
\medskip
\hrule\vskip3pt
\TabRow{$n$}{$f(P_{3,n})$}{$\firr(P_{3,n})$}{fraction}
\vskip3pt\hrule\vskip3pt
%\TabRow{1}{20}{0}{0}
%\TabRow{2}{852}{0}{0}
\TabRow{3}{46\ 456}{4}{0.000086}
\TabRow{4}{2\ 822\ 648}{502}{0.000178}
\TabRow{5}{182\ 881\ 520}{63\ 528}{0.000347}
\TabRow{6}{12\ 244\ 184\ 472}{8\ 936\ 642}{0.000729}
\TabRow{7}{839\ 660\ 660\ 268}{1\ 021\ 061\ 606}{0.001216}
\vskip4pt
\TabRow{8}{58\ 591\ 381\ 296\ 256}{104\ 616\ 665\ 442}{0.001785}
\TabRow{9}{4\ 140\ 106\ 747\ 178\ 292}{10\ 097\ 807\ 034\ 956}{0.002439}
\TabRow{10}{295\ 372\ 308\ 876\ 234\ 428}{933\ 108\ 975\ 633\ 950}{0.003159}
\TabRow{11}{21\ 234\ 538\ 315\ 776\ 214\ 604}% {83\ 524\ 658\ 345\ 543\ 604}{0.003933}
                                             % {83\ 524\ 658\ 345\ 544\ 036}{0.003933}
                                               {83\ 524\ 658\ 345\ 542\ 236}{0.003933}
\TabRow{12}{1\ 535\ 939\ 689\ 343\ 151\ 109\ 944}{7\ 302\ 086\ 329\ 627\ 303\ 222}{0.004754}
\vskip3pt\hrule
\bigskip
\centerline{ Table 1. }
}\bigskip

In this paper we propose an algorithm which allowed us to compute, for example, $\freg(P_{3,n})$
for $n\le 12$ (see Table 1). It seems hardly possible to generate as many as $1.53\times 10^{21}$
triangulations. Notice also that we used a preliminary very inefficient implementation of this algorithm.
The values of $\firr(P_{3,n})$ for $n\le 5$ are the same as in \cite[Table 1]{refKZ}.
The value of $\firr(P_{3,11})$ in the first arxiv version of the paper is wrong (the bug was in the LP-solver).

%%%%%%%%%%%%%%%%%%%%%%%%%%%%%%%%%%%%%%%%%%%%%%%%%%%%%%%%%%%%%%%
%%%%%%%%%%%%%%%%%%%%%%%%%%%%%%%%%%%%%%%%%%%%%%%%%%%%%%%%%%%%%%%
%%%%%%%%%%%%%%%%%%%%%%%%%%%%%%%%%%%%%%%%%%%%%%%%%%%%%%%%%%%%%%%
%%%%%%%%%%%%%%%%%%%%%%%%%%%%%%%%%%%%%%%%%%%%%%%%%%%%%%%%%%%%%%%
%%%%%%%%%%%%%%%%%%%%%%%%%%%%%%%%%%%%%%%%%%%%%%%%%%%%%%%%%%%%%%%
%%%%%%%%%%%%%%%%%%%%%%%%%%%%%%%%%%%%%%%%%%%%%%%%%%%%%%%%%%%%%%%
%%%%%%%%%%%%%%%%%%%%%%%%%%%%%%%%%%%%%%%%%%%%%%%%%%%%%%%%%%%%%%%
%%%%%%%%%%%%%%%%%%%%%%%%%%%%%%%%%%%%%%%%%%%%%%%%%%%%%%%%%%%%%%%
%%%%%%%%%%%%%%%%%%%%%%%%%%%%%%%%%%%%%%%%%%%%%%%%%%%%%%%%%%%%%%%
%%%%%%%%%%%%%%%%%%%%%%%%%%%%%%%%%%%%%%%%%%%%%%%%%%%%%%%%%%%%%%%
%%%%%%%%%%%%%%%%%%%%%%%%%%%%%%%%%%%%%%%%%%%%%%%%%%%%%%%%%%%%%%%

\section{Counting all primitive triangulations of a fixed width}\label{sect.f}

\subsection{Inclusion-exclusion algorithm}\label{sect.inclu-exclu}
Recall the dynamic programming algorithm \cite[\S2]{refOre2022} (see also \cite[Appendix B]{refJHEP})
which was inspired by Kaibel and Ziegler's algorithm \cite[\S 2.2]{refKZ}.
It recursively computes $f(P)$ for polygons $P$ contained in $[0,m]\times\R$ for a fixed $m$.

We fix a positive integer $m$. An {\it admissible function} is a continuous function on
$[0,m]$ whose graph is a union of segments with endpoints in $\Z^2$.
Let us fix an admissible function $\ph_0$.
An {\it admissible shape} (or {\it $\ph_0$-admissible shape}) %if $\ph_0$ is not fixed)
is a set of the form
\begin{equation}\label{eq.shape}
    S = \{(x,y)\mid 0\le x\le m,\; \ph_0(x)\le y\le \ph(x)\},
\end{equation}
where $\ph$ is an admissible function such that $\ph_0(x)\le\ph(x)$ for any $x\in[0,m]$.
We define the {\it lower} and {\it upper boundaries} of a closed set $X\subset\R^2$ as follows:
\begin{equation*}
\begin{split}
   \lb(X) &= \{(x,y)\in X\mid y'<y \Rightarrow (x,y')\not\in X\}, \\% \quad\text{and}\\
   \ub(X) &= \{(x,y)\in X\mid y'>y \Rightarrow (x,y')\not\in X\}.
\end{split}
\end{equation*}
For example, if $S$ is as in \eqref{eq.shape}, then $\lb(S)$ is the graph of $\ph_0$ and $\ub(S)$ is the graph of $\ph$.

We say that a lattice polygon $Q$ is
a {\it primitive tile} in the following three cases:
\begin{itemize}
\item
      $Q$ is a primitive lattice triangle without vertical sides;
\item
      $Q$ is a primitive lattice triangle whose vertical side is contained in the boundary
      of the strip $[0,m]\times\R$;
\item
      $Q = \Delta_1 \cup \Delta_2$ where $\Delta_1$ and $\Delta_2$ are primitive lattice triangles
      whose intersection is their common vertical side.
\end{itemize}
A primitive tile $Q$ is {\it $S$-maximal} for an admissible shape $S$ if $Q \subset S$ and 
$\ub(Q)\subset\ub(S)$.
We say that $S'$ is an {\it admissible subshape} of an admissible shape $S$ and we write $S'\prec S$ if $S'$
is $S\setminus(Q_1\cup\dots\cup Q_k)$, $k\ge 1$, where $Q_1,\dots,Q_k$ are $S$-maximal primitive
tiles with pairwise disjoint interiors.%
\footnote{\ When removing $S$-maximal tiles, here and below we assume that
          their lower boundaries are not removed.}
In this case we set $\#(S',S)=k$.
Note that the relation “to be an admissible subshape” is not transitive.

The number of primitive lattice triangulations of an admissible shape $S$ can be recursively
computed by the following inclusion-exclusion formula (see \cite[Lemma 2.2]{refOre2022}):
\begin{equation}\label{eq.inclu-exclu}
   f(S) = \sum_{S'\prec S} (-1)^{\#(S',S)-1} f(S').
\end{equation}

This gives us the following algorithm.
In order to compute $f(S)$ we start by setting $f(S_0)=1$ where $S_0$ is the graph of $\ph_0$ (the shape
with empty interior).
Then, successively for $A=1,2,\dots,\Area(S)$, 
we compute $f(S')$ by formula \eqref{eq.inclu-exclu} for all shapes $S'\subset S$ of area $A$
using the the results of computation for smaller areas.

Note that, when computing $f(S')$ for the shapes of area $A$, we need to keep
the results of previous computations only for the shapes of area $A-j$ with $j\le m$.

%%%%%%%%%%%%%%%%%%%%%%%%%%%%%%%%%%%%%%%%%%%%%%%%%%%%%%%%%%%%%%%
%%%%%%%%%%%%%%%%%%%%%%%%%%%%%%%%%%%%%%%%%%%%%%%%%%%%%%%%%%%%%%%
%%%%%%%%%%%%%%%%%%%%%%%%%%%%%%%%%%%%%%%%%%%%%%%%%%%%%%%%%%%%%%%
%%%%%%%%%%%%%%%%%%%%%%%%%%%%%%%%%%%%%%%%%%%%%%%%%%%%%%%%%%%%%%%

\subsection{Shelling algorithm}\label{sect.shell}
In this section we give another algorithm for computing $f(S)$, which is based on
the approach from \cite{refOre1999} but with primitive tiles instead of simplices.

Let $T$ be a primitive lattice triangulation of an admissible shape $S$.
A {\it tile of} $T$ is a primitive tile which is a simplicial subcomplex of $T$.
A {\it left-ordered shelling} of $T$ is a sequence of admissible shapes
$(S_0,S_1,\dots,S_N)$ such that $S_0$ is the graph of $\ph_0$,
$S_N=S$, and $S_i=S_{i-1}\cup Q_i$ for each $i>0$, where
$Q_i$ is the leftmost among all
tiles $Q$ of $T$ such that $S_{i-1}\cup Q$ is an
admissible shape. The tile $Q_N$ is called {\it the last tile of} $T$.

The following observation plays the key r\^ole in a ``divide-and-conquer'' improvement
of the algorithm (see Section \ref{sect.dq}).

\begin{lemma}\label{lem.dq}
   The tile $Q_i$ is the rightmost among all tiles $Q$ of $T$ such that
   $S_i\setminus Q$ is an admissible shape.
\end{lemma}

\begin{proof} Suppose that on the right of $Q_i$ there is a tile $Q$ of $T$ such that 
$S_i\setminus Q$ 
is an admissible shape. Then $Q=Q_j$ for some $j<i$, that is $S_j=S_{j-1}\cup Q_j$
and $Q_j$ is the leftmost among tiles of $T$ whose attachment to $S_{j-1}$ produces an admissible shape.
However, we see in Figure~\ref{fig.dq} that on the left of $Q_j$ there exists a tile of $T$ which can be
attached to $S_{j-1}$ (this fact follows from \cite[Lemma~2.1]{refOre2022} applied to the region between
$\ub(S_i)$ and $\ub(S_j)$ on the left of $Q_j$). % after turning it upset down).
A contradiction.
\end{proof}

\begin{figure}\label{fig.dq}
	\centering
		\includegraphics[width=66mm]{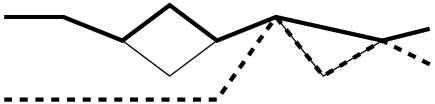}\hskip 5mm
		\put(-52,22){$Q_j$}
		%\put(-42,2){$Q=Q_j$}
		\put(-118,25){$Q_i$}
		\put(-216,35){$\ub(S_i)$}
		\put(-227,0){$\ub(S_{j-1})$}
\vskip-1mm
	\caption {To the proof of Lemma \ref{lem.dq}.}
	\label{fig.dq}
\end{figure}

For a primitive tile $Q$, we denote: $\xmin(Q) = \min_{(x,y)\in Q} x$,
$\xmax(Q) = \max_{(x,y)\in Q} x$.
Given an admissible shape $S$ and an integer $k\in\{0,\dots,m-1\}$, let
$f_k(S)$ be the number of primitive lattice triangulations $T$ of $S$ such that $k=\xmin(Q)$ where $Q$
is the last tile of $T$. For the graph of $\ph_0$ (denote it by $S_0$) we set by definition
\begin{equation}\label{fk(S0)}
                               f_0(S_0)=1    \quad\text{ and }\quad\text{ $f_k(S_0)=0$ for $k\ge 1$.}
\end{equation}

Let $M_k(S)$ be the set of $S$-maximal primitive tiles $Q$ such that $\xmin(Q)=k$.
The following recurrent relation immediately follows from the definitions:
\begin{equation}\label{eq.shell}
                f_k(S) = \sum_{Q\in M_k(S)} \sum_{l=0}^{\xmax(Q)-1} f_l(S\setminus Q).
\end{equation}

This gives us the following dynamic programming algorithm for computation of $f(S)$ for
a given admissible shape $S$ of width $m$.
We start by setting \eqref{fk(S0)}.
Then, successively for $A=1,2,\dots,\Area(S)$, 
we compute $f_k(S')$, $k=1,\dots,m-1$, by formula \eqref{eq.shell} for all shapes $S'\subset S$ of area $A$
using the the results of computation for smaller areas. Finally, we set
\begin{equation}\label{eq.f(S)}
                                          f(S)=\sum_k f_k(S).
\end{equation}

\noindent{\bf Remark \remI.}
Note that it is not necessary to compute $f_k(S')$ in the cases when there exists a point $(x,y)\in S'\cap\ub(S)$
with $x\le k$.
\medskip

When computing $f_k(S')$ for the shapes of a fixed area $A$, for the sake of memory optimization, it is
reasonable first to compute $f_{m-1}$ for all shapes, then $f_{m-2}$, and so on. In this case, when
computing $f_{k_0}$ for the shapes of area $A_0$, we need to keep the data only for $2m+1$ pairs $(A,k)$:
for $(A_0,k)$, $k_0\le k< m$,          %% m-k0
for $(A_0-1,k)$, $0\le k < m$,         %% m
and for $(A_0-2,k)$, $0\le k \le k_0$. %% k0+1

Even with this optimization, the shelling algorithm consumes about twice more memory
than the inclusion-exclusion algorithm
from Section~\ref{sect.inclu-exclu}. This is why we did not use it for the computation of $f(m,n)$ reported in
\cite[\S 2.2]{refOre2022}, \cite[\S 1.5]{refOre2026}.%
\footnote{\ See \url{https://www.math.univ-toulouse.fr/~orevkov/tr.html} for the computed values of $f(m,n)$.}
However, the shelling algorithm is faster.
Indeed, 
the total number of additions in \eqref{eq.inclu-exclu}
is the number of pairs $(S,S')$ with $S'\prec S$,
whereas the total number of additions in \eqref{eq.shell}
is the number of pairs $(S,Q)$, where $S$ is an admissible shape and $Q$ is an $S$-maximal tile.
The shelling algorithm is also easier for programming.

%%%%%%%%%%%%%%%%%%%%%%%%%%%%%%%%%%%%%%%%%%%%%%%%%%%%%%%%%%%%%%%
%%%%%%%%%%%%%%%%%%%%%%%%%%%%%%%%%%%%%%%%%%%%%%%%%%%%%%%%%%%%%%%
%%%%%%%%%%%%%%%%%%%%%%%%%%%%%%%%%%%%%%%%%%%%%%%%%%%%%%%%%%%%%%%
%%%%%%%%%%%%%%%%%%%%%%%%%%%%%%%%%%%%%%%%%%%%%%%%%%%%%%%%%%%%%%%

\subsection{``Divide-and-conquer'' improvement of the shelling algorithm}\label{sect.dq}
Let $m>0$ still be fixed.
Let $\sigma$ be the central symmetry in $\R^2$ with respect to the point $(m/2,0)$.
Given an admissible function $\ph$, we set $\ph^*(x) = -\ph(m-x)$, i.e., the graph of $\ph^*$ is the image
of the graph of $\ph$ under $\sigma$.

Let $P$ be a $\ph_0$-admissible shape and let $\ph_1=\ub(P)$.
For a $\ph_0$-admissible shape $S\subset P$, we set
$S^*=\sigma(S')$, where $S'=(P\setminus S)\cup\ub(S)$.
It is a $\ph_1^*$-admissible shape contained in $P^*=\sigma(P)$.
Lemma~\ref{lem.dq} immediately implies the following two propositions.

\begin{proposition}\label{prop.dq1}
Let $T$ be a primitive triangulation of $P$ and $(S_0,S_1,\dots,S_N)$ be its left-ordered shelling.
Then the left-ordered shelling of $\sigma(T)$ is
$(S_N^*,\dots,S_1^*,S_0^*)$.
\end{proposition}

Let $f_{2,k}(S)$ 
be the number of primitive lattice triangulations $T$ of $S$ such that $k=\xmin(Q)$
and $\Area(Q)=2$, where $Q$ is the last tile of $T$ (the area condition means that $Q$ is a union of
two triangle with common vertical side).

 Let $\cS_A(P)$ be the set of all admissible shapes of area $A$ contained in $P$.

\begin{proposition}\label{prop.dq2}
Let $A$ be an integer such that $0<A<\Area(P)$.
Then 
\begin{equation}\label{eq.dq}
    f(P) = \sum_{k+l<m}\Bigg(\sum_{S\in\cS_A(P)}\! f_k(S)f_l(S^*) \; +  \!\!
                             \sum_{S\in\cS_{A+1}(P)}\! f_{2,k}(S)f_l(S^*)\Bigg)\,.
\end{equation}
\end{proposition}

The improved shelling algorithm has two phases.
On the first phase we choose $A$ between $0$ and $\Area(P)$, close to $\Area(P)/2$ 
(the optimal choice may depend on $P$) and, using \eqref{eq.shell}, compute all the ingredients of \eqref{eq.dq}.
The shapes mentioned in Remark \remI\ above may be ignored in this computation.
On the second phase we apply \eqref{eq.dq}.

This improvement % of the shelling algorithm 
is especially efficient when $P$ is centrally symmetric.
Then $\ph_1^*=\ph_0$ and a separate computation of the $f_k(S^*)$ is not needed.
In this case the best choice of $A$ is certainly $\Area(P)/2$ (note that the area of any centrally symmetric
lattice polygon is even). 

%%%%%%%%%%%%%%%%%%%%%%%%%%%%%%%%%%%%%%%%%%%%%%%%%%%%%%%%%%%%%%%
%%%%%%%%%%%%%%%%%%%%%%%%%%%%%%%%%%%%%%%%%%%%%%%%%%%%%%%%%%%%%%%
%%%%%%%%%%%%%%%%%%%%%%%%%%%%%%%%%%%%%%%%%%%%%%%%%%%%%%%%%%%%%%%
%%%%%%%%%%%%%%%%%%%%%%%%%%%%%%%%%%%%%%%%%%%%%%%%%%%%%%%%%%%%%%%
%%%%%%%%%%%%%%%%%%%%%%%%%%%%%%%%%%%%%%%%%%%%%%%%%%%%%%%%%%%%%%%
%%%%%%%%%%%%%%%%%%%%%%%%%%%%%%%%%%%%%%%%%%%%%%%%%%%%%%%%%%%%%%%
%%%%%%%%%%%%%%%%%%%%%%%%%%%%%%%%%%%%%%%%%%%%%%%%%%%%%%%%%%%%%%%
%%%%%%%%%%%%%%%%%%%%%%%%%%%%%%%%%%%%%%%%%%%%%%%%%%%%%%%%%%%%%%%
%%%%%%%%%%%%%%%%%%%%%%%%%%%%%%%%%%%%%%%%%%%%%%%%%%%%%%%%%%%%%%%
%%%%%%%%%%%%%%%%%%%%%%%%%%%%%%%%%%%%%%%%%%%%%%%%%%%%%%%%%%%%%%%
%%%%%%%%%%%%%%%%%%%%%%%%%%%%%%%%%%%%%%%%%%%%%%%%%%%%%%%%%%%%%%%

\section{Counting regular primitive triangulations of a fixed width}

\subsection{A general description of the algorithm}\label{sect.reg1}
Let $T$ be a simplicial complex in $\R^2$ and let $P$ be its support.
The main examples for us are triangulations of admissible shapes (see Section~\ref{sect.inclu-exclu})
whose upper and lower boundaries may have common intervals.
Let $\cH(T)$ be the set of {\it $T$-linear} functions, i.e., continuous functions on $P$ which are linear on each face of $T$.
It is a real vector space whose dimension is the number of vertices of $T$.

Say that a function $h\in\cH(T)$ is $T$-{\it regular} 
if each simplex of $T$ (of any dimension) 
is the projection of a face of the lower boundary%
\footnote{\ Here the {\it lower boundary} of a polyhedron $\Pi\subset\R^2\times\R$ is
          $\{(p,z)\in\Pi\mid u<z \Rightarrow (p,u)\not\in\Pi\}$.}
of the convex hull of the graph of $h$; see Section~\ref{sect.weak} for the motivation of this definition.
Denote the set of $T$-regular functions on $P$ by $\Hreg(T)$. It is an open polyhedral cone in $\cH(T)$.
When $P$ is a polygon, $T$ is regular (see the definition in the introduction) if and only if $\Hreg(T)\ne\varnothing$.

The algorithm of recursive computation of $\freg(P)$ is based on the following observation.
Let $S_1$ and $S_2$ be admissible shapes such that $S_2$ is obtained from $S_1$ by attaching a
primitive tile (see the definitions in Section~\ref{sect.inclu-exclu}).
Let $T_1$ be a primitive lattice triangulation of $S_1$ and $T_2$ be its extension to $S_2$.
Suppose that there exists a $T_1$-regular function $h$ on $S_1$. Then the extendibility of $h$ to a
$T_2$-regular function on $S_2$, depends only on the values of $h$ at the lattice points 
of $\ub(S_1)$
and on the values of the partial derivative $\partial h/\partial y$ at the non-lattice points
of $\ub(S_1)\setminus\lb(S_1)$;
denote this finite sequence of numbers by $\pi_{T_1}(h)$.

This observation leads to the following modification of the shelling algorithm from Section~\ref{sect.shell}.
For each triangulation $T$ of an admissible shape $S$, denote the set of sequences $\pi_T(h)$ for
all $T$-regular functions $h$ by $C(T)$, i.e., $C(T)$ is the projection of $\Hreg(T)$ to $\R^{l_0+l_1}$,
where $l_0=\#(\ub(S)\cap\Z^2)$ and $l_1$ is the number of edges of $T$ on $\ub(S)\setminus\lb(S)$.
It is an open polyhedral cone in the linear subspace $\pi_T(\cH(T))$ of $\R^{l_0+l_1}$. The cone $C(T)$
is non-empty if and only if $T$ is regular.

For $S_1,S_2,T_1,T_2$ as above,
$C(T_2)$ can be computed knowing only $S_1$, $S_2$, and $C(T_1)$.
Then, using formulas similar to \eqref{eq.shell}, for each admissible shape $S$
we can recursively compute all cones realizable as $C(T)$ for primitive regular triangulations of $S$.
Moreover, we can compute them simultaneously
with their multiplicities (the multiplicity of a cone is
the number of primitive regular triangulations that realize it). Summing up the multiplicities of
all the non-empty cones for a given shape $S$, we obtain $\freg(S)$.

The ``divide-and-conquer'' trick from Section~\ref{sect.dq} also can be applied to this algorithm
(it allows us to conquer very little for the count of all triangulations, but to conquer a lot
for the count of regular triangulations).

%%%%%%%%%%%%%%%%%%%%%%%%%%%%%%%%%%%%%%%%%%%%%%%%%%%%%%%%%%%%%%%
%%%%%%%%%%%%%%%%%%%%%%%%%%%%%%%%%%%%%%%%%%%%%%%%%%%%%%%%%%%%%%%
%%%%%%%%%%%%%%%%%%%%%%%%%%%%%%%%%%%%%%%%%%%%%%%%%%%%%%%%%%%%%%%

\subsection{ Characterization of $T$-regular functions}\label{sect.T-reg}
Let $T$ and $P$ be as in the beginning Section~\ref{sect.reg1}.
Say that a 1-simplex of $T$ is an {\it isolated edge}, a {\it boundary edge}, or an {\it interior edge} of $T$
if the number of the adjacent 2-simplices is, respectively, zero, one, or two.
For a boundary edge $e$, we denote the 2-simplex of $T$ adjacent to $e$ by $\Delta_e$.
Say that edges $e_1,e_2$ of $T$ are {\it visible} from each other, if there exist interior points of 
the respective edges $q_1\in e_1$ and $q_2\in e_2$ such that
$P\cap[q_1,q_2]=\{q_1,q_2\}$.

Given $h\in\cH(T)$, an interior edge $e$ of $T$ is called {\it $h$-convex\/} if $h|_Q$ is convex 
but not linear, where $Q$ is the union of the 2-simplices of $T$ adjacent to $e$.
For a 2-simplex $\Delta$ of $T$, the linear extension of $h|_\Delta$ to
the whole plane will be denoted by $h_\Delta$.

\begin{lemma}\label{lem.T-reg}
Suppose that $P$ is connected and all the isolated edges of $T$ are on the boundary of the convex hull of $P$.
Then a function $h\in\cH(P)$ is $T$-regular if and only if %
the following conditions hold:
\begin{enumerate}
\item[(i)]
      each interior edge of $T$ is $h$-convex;
\item[(ii)]
      if an edge $[p,q]$ is visible from a boundary edge $e$ and $p\not\in e$, then $h(p) > h_{\Delta_e}(p)$;
\item[(iii)]
      if $e_1$ and $e_2$ are two distinct collinear isolated edges of $T$ having a common endpoint, then
      $h|_{e_1\cup e_2}$ is convex but not linear.
\end{enumerate}
\end{lemma}

\begin{proof}
It is evident that any $T$-regular function $h$ satisfies (i)--(iii).
Let us prove the converse.
Assume that (i)--(iii) hold.
Denote the convex hull of $P$ and the lower boundary of the convex hull of the graph of $h$ by $B$ and $\wt B$ respectively.
let $g$ be the function on $B$ such that $\wt B$ is the graph of $g$.
Let $\tilde h:p\mapsto(p,h(p))$ and $\tilde g:p\mapsto(p,g(p))$
be the natural bijections: between $P$ and the graph of $h$ and, respectively, between $B$ and $\wt B$.
Note that all vertices of $\wt B$ belong to $\tilde h(P)$.
We have to prove that $\tilde h(\Delta)$ is a face of $\wt B$ for any simplex $\Delta$ of $T$.

\smallskip
{\it Step 1.}
Let $\Delta$ be a 2-simplex of $T$. Choose a generic interior point $p\in\Delta$.
Let $\wt F$ be the face of $B$ containing the point $\tilde g(p)$ and 
let $F=\tilde g^{-1}(\wt F)$ be its projection to $\R^2$.
Let $q$ be a vertex of $F$.
Since the isolated edges are on the boundary of $B$, the segment $[p,q]$ crosses only interior and boundary edges of $T$.
Then (i) and (ii) imply that $h|_{[p,q]\cap P}$ extends to a piecewise linear convex function on the whole $[p,q]$,
which has a break-point at each intersection with an edge of $T$.
Hence $g(q)=h(q)\ge h_\Delta(q)$ and the equality is attained if and only if $q$ is a vertex of $\Delta$.
This is true for each vertex of $F$, hence, since $p$ is in their convex hull and both functions $g$ and $h_\Delta$
are affine linear on $F$, we conclude that $g(p)\ge h_\Delta(p)=h(p)$.
On the other hand, $g\le h$ everywhere on $P$, whence $F=\Delta$ and $\tilde h(\Delta)=\wt F$ as required.

\smallskip
{\it Step 2.}
Let us show that $\tilde h(e)$ is a face of $\wt B$ for any edge $e$ of $T$.
If $e$ is an interior or boundary edge, this follows from the result of Step 1.
So, let $e$ be an isolated edge of $T$. By hypothesis, it is contained in the boundary of $B$. Hence $\tilde h(e)\subset\tilde e$
for an edge $\tilde e$ of $\wt B$. Suppose that $e\ne\tilde e$. The endpoints of $\tilde e$ are vertices of $\wt B$,
hence they are lifts of vertices of $T$. Let $\tilde q$ be the nearest to $\tilde h(e)$
point of $\tilde e$ of the form $\tilde h(q)$ which is outside $\tilde e$. 
Let $p$ be the endpoint of $e$ nearest to $q$.
Then:
\begin{itemize}
\item $[p,q]$ is not an interior edge of $T$ because $e$ is on the boundary of $B$;
\item $[p,q]$ is not a boundary edge of $T$ because $\tilde h(\Delta_e)$ is a face of $\wt B$;
\item $[p,q]$ is not an isolated edge of $T$ by (iii).
\end{itemize}
Thus $[p,q]$ is not an edge of $T$. The function $g$ coincides with $h_{\Delta_e}$ on $\Delta_e\cup[p,q]$ and hence on any segment
$|p',q]$ where $p'$ is an interior point of $\Delta_e$.
However, this is impossible because
$h|_{[p',q]\cap P}$ extends to a convex piecewise linear function on $[p',q]$ which has a break-point
at the intersection with the boundary of $\Delta_e$ (see Step 1). 
\end{proof}

%%%%%%%%%%%%%%%%%%%%%%%%%%%%%%%%%%%%%%%%%%%%%%%%%%%%%%%%%%%%%%%
%%%%%%%%%%%%%%%%%%%%%%%%%%%%%%%%%%%%%%%%%%%%%%%%%%%%%%%%%%%%%%%
%%%%%%%%%%%%%%%%%%%%%%%%%%%%%%%%%%%%%%%%%%%%%%%%%%%%%%%%%%%%%%%

\subsection{ The polyhedral cones $C(T)$ %for primitive lattice triangulations 
                                }\label{sect.C(T)}
 In Section~\ref{sect.reg1} we
 defined the cone $C(T)$ of a regular triangulation of an admissible shape. 
 Here we precise this definition and describe the evolution of $C(T)$ when
 primitive tiles are attached to admissible shapes.

As in Section~\ref{sect.f}, we fix $m$ and $\ph_0$.
 From now on we assume that the function $\ph_0$ is convex. 
Let $T$ be a regular primitive lattice triangulation of an admissible shape $S$
(it may  have isolated edges if $\ub(S)$ and $\lb(S)$ have common intervals).

Let $V=V(S)$ be the set of lattice points on $\ub(S)$ and $E=E(S)$ be the set of edges
of $\ub(S)$ which are not contained in $\lb(S)$. Denote the midpoint of an edge $e$ by $q_e$. 
Let $\cB(S)$ be the set of real-valued functions on $V\cup E$.
Then $C(T)$ is defined as the image of $\Hreg(T)$ under the linear mapping $\pi_T:\cH(T)\to\cB(S)$,
$h\mapsto u$, where
\begin{equation}\label{eq.piT}
  u(p)=h(p)\;\text{ for $p\in V(S)$},
  \qquad u(e)=\frac{\partial h}{\partial y}(q_e)\;\text{ for $e\in E(S)$}.
\end{equation}

Now we forget about $T$ till Proposition~\ref{prop.C(T)}.
Let $Q$ be an $S$-maximal primitive tile. Set $S'=S\setminus Q$, $V'=V(S')$, $E'=E(S')$.
Let $\cB(S,Q)$ be the set of functions on $V\cup V'\cup E'$.
Set
\begin{equation}\label{eq.EQ}
     E_Q=\{e\in E\mid e\subset Q\},\qquad
     E'_Q=\{e'\in E'\mid e'\subset Q\}
\end{equation}

Let $u\in\cB(S,Q)$. 
For $e=[p,p']\in E'$, let $h_e:\R^2\to\R$ be the linear function such that
$$
     h_e(p)=u(p), \qquad h_e(p')=u(p'), \qquad
       \tfrac{\partial}{\partial y}h_e = u(e).
$$
For $e\in E_Q$, let $\Delta_e$ %=[p_1,p_2,p_3]$ 
be the 2-simplex of $S$ adjacent to $e$ and
$h_e:\R^2\to\R$ be the linear function whose values at the vertices of $\Delta_e$ are the values of $u$.
% such that $h_e(p_i)=u(p_i)$, $i=1,2,3$.
%
Say that $u\in\cB(S,Q)$ is {\it regular} if it satisfies the following conditions motivated by Lemma~\ref{lem.T-reg}:

\smallskip
\begin{enumerate}
\smallskip
\item[(I)]
            if $e\in E_Q$, $e'\in E'_Q$, and $e\cap e'\ne\varnothing$, then $u(e)>u(e')$;
\smallskip
\item[(II)]
            if $\Area(Q)=2$ and $\ub(Q)=[p_0,p_1]\cup [p_1,p_2]$, then
            $u(p_2)>h_{[p_0,p_1]}(p_2)$;
\smallskip
\item[(III)] if $e\in E_Q$, $[p,q]$ is an edge of $\ub(S')$ visible from $e$,
            and $p\not\in e$, then $u(p) > h_e(p)$
(note that if $E_Q=\{e_1,e_2\}$ and $e_2$ is closer to $p$ than $e_1$,
            then this condition for $e_2$ implies this condition for $e_1$);%
\smallskip
\item[(IV)]  if $e'\in E'\setminus E'_Q$, $p\in V\setminus V'$, and an edge of $\ub(Q)$ is visible from $e'$,
            then $u(p) > h_{e'}(p)$.
\end{enumerate}

\smallskip\noindent
Denote the set of regular elements of $\cB(S,Q)$ by $\Breg(S,Q)$.
Similarly to $C(T)$, it is a relatively open polyhedral cone in the vector space $\cB(S,Q)$.
It is defined by a finite number of explicit homogeneous linear equation and strict inequalities.

Let $\PC(S)$ be the set of all relatively open polyhedral cones
in $\cB(S)$ including the empty set.%
\footnote{\ In fact, nothing changes if we define $\PC(S)$ as the set of all subsets of $\cB(S)$.}
Let us define a mapping $\rho_{S,Q}:\PC(S')\to\PC(S)$ as follows.
Let
\begin{equation}\label{eq.piSQ}
     \pi_{S,Q}:\cB(S,Q)\to\cB(S), \qquad \pi_{S',Q}:\cB(S,Q)\to\cB(S')
\end{equation}
be the linear projections $\pi_{S',Q}(u) = u|_{E'\cup V'}$ and $\pi_{S,Q}(u)=u_1$, where
$u_1$ coincides with $u$ on $(V\cup E)\setminus E_Q$
and $u_1(e)=\frac\partial{\partial y} h_e$ for $e\in E_Q$.
Then, for $C\in\PC(S')$, we set
\begin{equation}\label{eq.rho}
         \rho_{S,Q}(C) = \pi_{S,Q}\Big( \Breg(S,Q) \,\cap\, \pi_{S',Q}^{-1}( C ) \Big).
\end{equation}

\begin{proposition}\label{prop.C(T)}
In the above notation, suppose that $Q$ is a tile of $T$ and
let $T'$ be the triangulation of $S'$ induced by $T$. Then $C(T) = \rho_{S,Q}( C(T') )$.
\end{proposition}

\begin{proof} 
Roughly speaking, this fact directly follows from definitions and Lemma~\ref{lem.T-reg}.

\smallskip
{\it Inclusion} $C(T) \subset \rho_{S,Q}(C(T'))$. 
Let $u\in C(T)$. Then $u=\pi_T(h)$ for some $h\in\Hreg(T)$.
Let $u_1$ be the ``restriction'' of $h$ to $V\cup V'\cup E'$,
i.e., $u_1$ is defined by \eqref{eq.piT} but with $E'$ and $V\cup V'$ instead of $E(S)$ and $V(S)$.
The $T$-regularity of $h$ implies that $u_1$ satisfies (I)--(IV), i.e., $u_1\in\Breg(S,Q)$.
We also have $u_1|_{E'\cup V'}=\pi_{T'}(h)\in C$, hence $u_1\in \Breg(S,Q) \,\cap\, \pi_{S',Q}^{-1}( C )$.
Since $u = u_1|_{E\cup V} = \pi_{S,Q}(u_1)$, we conclude that $u$ belongs to the
right hand side of \eqref{eq.rho}, i.e., $u\in\rho_{S,Q}(C)$.

\smallskip
{\it Inclusion} $\rho_{S,Q}(C(T')) \subset C(T)$.
Let $u\in\rho_{S,Q}(C(T'))$. Then $u=\pi_{S,Q}(u_1)$ where
\begin{equation}\label{eq.C(T).proof}
          u_1\in \Breg(S,Q) \,\cap\, \pi_{S',Q}^{-1}( C(T') ).
\end{equation}
The fact that $u_1\in\pi_{S',Q}^{-1}( C(T') )$ means that $u_1$ is a function on $V\cup V'\cup E'$
such that $u_1|_{V'\cup E'}=\pi_{T'}(h)$ for some $h\in\Hreg(T')$.
% whose restriction to $V'\cup E'$ coincides with the restriction of a function $h\in\Hreg(T')$.
Then $h$ extends to a function $h_1\in\cH(T)$ whose ``restriction'' to $V\cup V'\cup E'$ is $u_1$,
i.e., $u_1$ is defined by \eqref{eq.piT} but with $E'$ and $V\cup V'$ instead of $E(S)$ and $V(S)$.
%The fact that $u_1\in\Breg(S,Q)$ means that $u_1$ satisfies (I)--(IV). 
We have $u_1\in\Breg(S,Q)$ (see \eqref{eq.C(T).proof}), hence $u_1$ satisfies (I)--(IV). 

Let us show that $h$ and $T$ satisfy Conditions (i)--(iii) of Lemma~\ref{lem.T-reg}.
Indeed, all interior edges of $T'$ are $h$-convex because $h\in\Hreg(T')$, and the other interior edges of $T$
are $h$-convex by (I) and (II). Thus (i) holds. 
Condition (iii) holds for $T$ because it holds for $T'$.
Let us show that $h$ satisfies Condition (ii) for and pairs of boundary edges $e_1,e_2$ of $T$.
Indeed,
\begin{itemize}
\item
if $e_1,e_2\in\ub(S')$, then Condition (ii) follows from the fact that $h\in\Hreg(T')$;
\item
if $e_1,e_2\in\ub(Q)$, then Condition (ii) follows from (II);
\item
If $e_1\in\ub(Q)$ and $e_2\in\ub(S')$, then Condition (ii) follows from (III) and (IV);
\item
Otherwise Condition (ii) follows from the fact that
no edge is visible from a boundary edge of $T$ which is not contained in $\ub(S)$.
\end{itemize}
Thus $h\in\Hreg(T)$ by Lemma~\ref{lem.T-reg}, hence $u=\pi_T(h)\in C(T)$.
\end{proof}

The following fact is evident (recall that $\ph_0$ is convex).

\begin{lemma}\label{lem.C(T0)}
Let $S_0=\mathrm{graph}(\ph_0)$ be the initial admissible shape and let $T_0$ be its regular triangulation
(which is unique).
Then $C(T_0)$ is the set of $u\in\cB(S_0)$ such that for any two consecutive collinear edges
$[p_0,p_1]$ and $[p_1,p_2]$ with $p_i=(x_i,y_i)$ one has
\begin{equation}\label{eq.C(T0)}
            \frac{u(p_2) - u(p_1)}{x_2 - x_1} > \frac{u(p_1) - u(p_0)}{x_1 - x_0}.
\end{equation}
\end{lemma}

%%%%%%%%%%%%%%%%%%%%%%%%%%%%%%%%%%%%%%%%%%%%%%%%%%%%%%%%%%%%%%%
%%%%%%%%%%%%%%%%%%%%%%%%%%%%%%%%%%%%%%%%%%%%%%%%%%%%%%%%%%%%%%%
%%%%%%%%%%%%%%%%%%%%%%%%%%%%%%%%%%%%%%%%%%%%%%%%%%%%%%%%%%%%%%%

\subsection{ Gluing regular triangulations of admissible shapes }\label{sect.glue}

In order to adapt the ``divide-and-conquer'' improvement (see Section~\ref{sect.dq}) for
the case of regular triangulations we shall use the following Proposition~\ref{prop.glue}.
Let $P$ be a convex admissible shape which contains and admissible shape $S$.
As in Section~\ref{sect.dq}, we set $\sigma(x,y)=(m-x,-y)$ and
$S^*=\sigma(S')$, where $S'=(P\setminus S)\cup\ub(S)$.
We have $S\cap S'=\ub(S)=\lb(S')$ and $\ub(S^*)=\sigma(\ub(S))$.
Let $V=V(S)$ and $E=E(S)$ be as in Section~\ref{sect.C(T)} and let $V^*=V(S^*)$ and $E^*=E(S^*)$.
Note that $V^*=\sigma(V)$ but it may happen that $E^*\ne\sigma(E)$.

Say that elements $u\in\cB(S)$ and $u'\in\cB(S^*)$ are {\it compatible} if
\begin{enumerate}
\item [$1^\circ.$] $u(p) = u'(\sigma(p))$ for any $p\in V$;
\item [$2^\circ.$] $u(e) + u'(\sigma(e)) < 0$ if $e\in E$ and $\sigma(e)\in E^*$.
\end{enumerate}
Let $\cB_\comp(P,S)\subset\cB(S)\times\cB(S^*)$ be the set of pairs of compatible elements.
For $C\in\PC(S)$ and $C'\in\PC(S^*)$ we set
\begin{equation}\label{eq.glue}
   \langle C,C' \rangle =
     \begin{cases}
        1,  & \text{if }\; \big(C\times\cB(S^*)\big) \cap \big(\cB(S)\times C'\big)\cap\cB_\comp(P,S) \ne \varnothing,\\
        0,  & \text{otherwise.}
     \end{cases}
\end{equation}

\begin{proposition}\label{prop.glue} Let $T$ and $T'$ be primitive lattice triangulations of $S$ and $S'$ respectively.

(a). The triangulation $T\cup T'$ of $P$ is regular if and only if
$\langle C(T), C(\sigma(T'))\rangle = 1$.

(b). If $T$ and $T'$ are regular and $\ub(S)$ has at most two edges,
     then $T\cup T'$ is regular.
\end{proposition}

\begin{proof} (a). Let $h\in\Hreg(T)$, $h'\in\Hreg(T')$, and let
$$
     u=\pi_T(h)\in\cB(S), \qquad u'=\pi_{\sigma(T')}(h'\circ\sigma)\in\cB(S^*).
$$
Condition $1^\circ$ means that $h$ and $h'$ can be glued along $\ub(S)$, i.e.,
there exists $h_1\in\cH(T\cup T')$ such that $h_1|_S=h$ and $h_1|_{S'}=h'$.
Then Condition $2^\circ$ means that each interior edge of $T\cup T'$ is $h_1$-convex.

\smallskip
(b). Let $h$ and $h'$ be $T$-regular and $T'$-regular functions respectively. Since $\ub(S)$ has at most two edges,
there exist a constant $\alpha$ and a linear function $l$ on $S'$ such that $h'_1=\alpha h'+l$ is $T'$-regular
and coincides with $h$ on $\ub(S)$.

Suppose that $\ub(S)$ has one edge or two collinear edges. Let $g$ be a linear function vanishing on $\ub(S)$.
Then the function, whose restrictions to $S$ and $S'$ are $h$ and $h'_1+\beta g$,
is $(T\cup T')$-regular for $\beta\gg 1$.

Suppose now that $\ub(S)$ has two non-collinear edges. Let $S'$ be convex and $S$ is not.
Since $\ub(S)$ has only two edges, by adding linear functions to $h$ and $h'$, we may achieve that
they vanish on $\ub(S)$.
The convex hull $\wt S$ of $S$ is $S\cup\Delta$, where $\Delta$ is a triangle.
Let $\wt T$ be the triangulation of $\wt S$
obtained from $T$ by adding $\Delta$ as a 2-simplex.
Since $h$ is $T$-regular, it extends to a $\wt T$-regular function $\tilde h$ on $\wt S$.
By assumption, $\tilde h|_\Delta=0$.
Then the function, whose restrictions to $S$ and $S'$ are $h$ and $\varepsilon h'$,
is $(T\cup T')$-regular for $0<\varepsilon\ll 1$.
\end{proof}

%%%%%%%%%%%%%%%%%%%%%%%%%%%%%%%%%%%%%%%%%%%%%%%%%%%%%%%%%%%%%%%
%%%%%%%%%%%%%%%%%%%%%%%%%%%%%%%%%%%%%%%%%%%%%%%%%%%%%%%%%%%%%%%
%%%%%%%%%%%%%%%%%%%%%%%%%%%%%%%%%%%%%%%%%%%%%%%%%%%%%%%%%%%%%%%

\subsection{ Shelling algorithm for regular triangulations
             and its ``divide-and-conquer'' improvement }\label{sect.rec}
We still fix $m$ and $\ph_0$ (with convex $\ph_0$).
For an admissible shape $S$ and for $C\in\PC(S)$,
let $\freg_C(S)$ be the number of primitive triangulations $T$ of $S$ such that $C=C(T)$,
in particular, $\freg_\varnothing(S)=\firr(S)$. % (recall that $\varnothing\in\PC(S)$).
Let $\freg_{C,k}(S)$
be the number of primitive triangulations $T$ of $S$ such that $C=C(T)$ and $k=\xmin(Q)$ where $Q$
is the last tile of $T$, and let $\freg_{C,2,k}(S)$ be the number of those of them
for which $\Area(Q)=2$ (cf.~Section~\ref{sect.shell}).
Set
$$
     F(S) = \!\sum_{C\in\PC(S)}\!\! \freg_C(S)\, C, \qquad
     F_k(S) = \!\sum_{C\in\PC(S)}\!\! \freg_{C,k}(S)\, C, \qquad
     F_{2,k}(S) = \!\sum_{C\in\PC(S)}\!\! \freg_{C,2,k}(S)\, C.
$$
These are formal sums of all elements of $\PC(S)$ with integer coefficients
(multiplicities). It is clear that only finite number of the coefficient is non-zero.
In other words, $F(S)$, $F_k(S)$, and $F_{2,k}(S)$ are elements of the free abelian group $\cA(S)$ with basis $\PC(S)$.

For an $S$-maximal tile $Q$,
we extend $\rho_{S,Q}$ (see \eqref{eq.rho})
to a group homomorphism $\cA(S\setminus Q)\to\cA(S)$, which we also denote by $\rho_{S,Q}$.
Then the analogue of \eqref{eq.shell} for regular triangulations takes the form
$$
                    F_k(S) = \sum_{Q\in M_k(S)} \sum_{l=0}^{\xmax(Q)-1} \rho_{S,Q}\big(F_l(S\setminus Q)\big)
$$
and the analogue of the initial conditions \eqref{fk(S0)} takes the form
$$
                       F_0(S_0)=C(T_0)    \quad\text{ and }\quad\text{ $F_k(S_0)=0$ for $k\ge 1$,}
$$
where $S_0$ and $C(T_0)$ are as in Lemma~\ref{lem.C(T0)}. The analogue of \eqref{eq.f(S)} is
$F(S) = \sum_k F_k(S)$. The coefficient of $\varnothing$ in $F(S)$ is $\firr(S)$.

The analogue of \eqref{eq.dq} is
\begin{equation}\label{eq.regdq}
    \freg(P) = \sum_{k+l<m}\Bigg(\sum_{S\in\cS_A(P)}\! \big\langle F_k(S),\,F_l(S^*)\big\rangle \; +  \!\!
                             \sum_{S\in\cS_{A+1}(P)}\! \big\langle F_{2,k}(S),\,F_l(S^*)\big\rangle \Bigg)\,,
\end{equation}
where
$$
     \langle A,B\rangle = \sum_{i,j} a_i b_j \langle C_i, C_j \rangle
     \quad\text{for}\quad A = \sum a_i C_i, \quad B=\sum b_j C_j,
$$
and the numbers $\langle C_i, C_j \rangle\in\{0,1\}$ are defined by \eqref{eq.glue}.
Note that, when computing the brackets $\langle\,,\rangle$ in \eqref{eq.regdq} for the shapes $S$ with
at most two edges of $\ub(S)$, by Proposition~\ref{prop.glue}(b) 
we have $\langle C_i,C_j\rangle=0$ if and only if $C_i=C_j=\varnothing$.

With these formulas, the shelling algorithm from Section~\ref{sect.shell} and its improvement
from Section~\ref{sect.dq} repeat word-by-word in the case of regular triangulation.

%%%%%%%%%%%%%%%%%%%%%%%%%%%%%%%%%%%%%%%%%%%%%%%%%%%%%%%%%%%%%%%
%%%%%%%%%%%%%%%%%%%%%%%%%%%%%%%%%%%%%%%%%%%%%%%%%%%%%%%%%%%%%%%
%%%%%%%%%%%%%%%%%%%%%%%%%%%%%%%%%%%%%%%%%%%%%%%%%%%%%%%%%%%%%%%

\subsection{ Regular and weakly regular triangulations }\label{sect.weak}
\begin{figure}%\label{fig.weak}
	\centering
		\includegraphics[width=20mm]{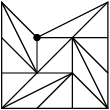}\hskip 5mm
	        \put(-39,45){$p$}
\vskip-1mm
	\caption {A weakly regular but not regular triangulation.}
	\label{fig.weak}
\end{figure}

Say that a triangulation is {\it weakly regular} if there exists a continuous function which is
linear on each 2-face and is convex non-linear in a neighborhood of each edge.
For example, the triangulation in Figure~\ref{fig.weak} is weakly regular but not regular.

It is clear that a weakly regular triangulation of a convex polygon is regular.
By this reason regular triangulations can be replaced by weakly regular in the algorithms
in Section~\ref{sect.rec}, i.e., Conditions (III) and (IV) can be removed from the definition
of the polyhedral cones $\Breg(S,Q)$ in Section~\ref{sect.C(T)}.
However, the usage of regular triangulations (rather than weakly regular) serves as a `branch-and-bound'
feature of the algorithm. For example, in the case $m=3$ and $\ph_0=0$, all extensions of the triangulation
in Figure~\ref{fig.weak} to admissible shapes $S$ such that $p\in\ub(S)$
% containing the point $p$ on their upper boundaries
are weakly regular but not regular.
Therefore, all the corresponding cones $C(T)$ would be computed in vain if Conditions (III) and (IV) are omitted.

%%%%%%%%%%%%%%%%%%%%%%%%%%%%%%%%%%%%%%%%%%%%%%%%%%%%%%%%%%%%%%%
%%%%%%%%%%%%%%%%%%%%%%%%%%%%%%%%%%%%%%%%%%%%%%%%%%%%%%%%%%%%%%%
%%%%%%%%%%%%%%%%%%%%%%%%%%%%%%%%%%%%%%%%%%%%%%%%%%%%%%%%%%%%%%%

\subsection{A uniform tile-attachment procedure}\label{sect.unif}
In this section we propose a slight modification of the algorithm in order to
avoid different treatment of the boundary edges and isolated edges in
the tile-attachment procedure described in Section~\ref{sect.C(T)}.
This uniformization is especially convenient if one applies the dimension reduction
discussed in Section~\ref{sect.dim}.

Fix $m$ and a convex $\ph_0$. For an admissible shape $S$, we denote the set of all
edges of $\ub(S)$ by $E^+(S)$. Thus $E(S)$ %(see Section~\ref{sect.C(T)})
is a subset of $E^+(S)$.
Let $E_0^+=E^+(S_0)$ where $S_0$ is the graph of $\ph_0$.
%(the admissible shape without 2-simplices).

Let $T$ be a primitive lattice triangulation of an admissible shape $S$.
Define set of {\it enhanced $T$-linear functions} as
$\cH^+(T)=\cH(T)\times\cE$,
where $\cE$ is the set of functions on $E_0^+$.
 Say that an enhanced function $(h,u)\in\cH^+(T)$ is {\it $T$-regular} if
$h$ is $T$-regular and, for any $e\in E^+$ and for any vertex $p$ of $T$ such that $p\not\in e$,
one has
\begin{equation}\label{eq.unif}
                                       h(p)>h_e(p),
\end{equation}
where $h_e$ is
the linear function defined by the conditions $h_e|_e=h|_e$ and $\tfrac\partial{\partial y}h_e=u(e)$.
Denote the set of $T$-regular enhanced functions by $\Hreg^+(T)$.

Let $\cB^+(S)$ be the set of functions on $V\cup E^+$, where $V=V(S)=\ub(S)\cap\Z^2$ is the same
as in Section~\ref{sect.C(T)} and $E^+=E^+(S)$.
Set $C^+(T) = \pi_T^+\big(\Hreg^+(T)\big)$, where $\pi_T^+:\cH^+(T)\to\cB^+(S)$
(cf. \eqref{eq.piT}) is the mapping
$(h,u_0)\mapsto u$, where
$$
  u(p)=h(p)\quad(p\in V), \qquad 
  u(e)=\tfrac{\partial h}{\partial y}(q_e)\quad(e\in E), \qquad
  u(e)=u_0(e)\quad (e\in E^+\setminus E).
$$

\begin{proposition}\label{prop.unif}
(a). $C(T)=\varnothing$ if and only if $C^+(T)=\varnothing$.

(b). If $S$ does not have isolated edges, i.e., $E(S)=E^+(S)$, then $C(T)=C^+(T)$.
\end{proposition}

\begin{proof}
The projection of $\cH^+(T)=\cH(T)\times\cE$ to the first factor surjectively maps $\Hreg^+(T)$ onto $\Hreg(T)$.
Indeed, if $h\in\Hreg(T)$, then $(h,u)\in \Hreg^+(T)$ for $u\in\cE$ such that $u(e)\ll 0$ for each $e\in E^+$.
Thus both statements (a) and (b) follow from the fact that the diagram
%$\pi_T^+$ is the composition of this projection with
%$\pi_T$
\[
\begin{tikzcd}
   (h,u)\arrow[mapsto]{d}\\
     h
\end{tikzcd}
%\begin{tikzcd} \in\\ \in \end{tikzcd}
\begin{tikzcd}
   \cH^+(T) \rar["\pi_T^+"] \dar & \cB^+(S) \dar \\
   \cH(T)   \rar["\pi_T"]        & \cB(S) 
\end{tikzcd}
%\begin{tikzcd}/ \ni\\ \ni \end{tikzcd}
\begin{tikzcd}
    u\arrow[mapsto]{d} \\
    u|_{V\cup E} 
\end{tikzcd}
\]
commutes.
\end{proof}

Starting from \eqref{eq.EQ} till the end of Section~\ref{sect.rec}, everything (except the proofs and Lemma~\ref{lem.C(T0)})
repeats word-by-word if the superscripts `$+$' %$^+$ 
are added everywhere to $E$, $C$, $\cB$, $\pi$, and $\rho$.
The proofs can be easily adapted. % In Lemma~\ref{lem.C(T0)}, the inequalities 
The cone $C^+(T_0)$ (cf.~Lemma~\ref{lem.C(T0)}) is given by the inequalities \eqref{eq.C(T0)} and \eqref{eq.unif}.

%%%%%%%%%%%%%%%%%%%%%%%%%%%%%%%%%%%%%%%%%%%%%%%%%%%%%%%%%%%%%%%
%%%%%%%%%%%%%%%%%%%%%%%%%%%%%%%%%%%%%%%%%%%%%%%%%%%%%%%%%%%%%%%
%%%%%%%%%%%%%%%%%%%%%%%%%%%%%%%%%%%%%%%%%%%%%%%%%%%%%%%%%%%%%%%

\subsection{ Dimension reduction for $C(T)$ }\label{sect.dim}

Let $G$ be the additive group of the vector space of affine linear functions on $\R^2$.
It is isomorphic to the additive group $\R^3$. The group $G$ acts by linear automorphisms $h\mapsto h+l$, $l\in G$,
on the spaces $\cH(T)$ so that the polyhedral cones $\Hreg(T)$ are invariant.
This action naturally extends to an action on all the spaces of functions considered in the paper
($\cH^+(T)$, $\cB(S)$, $\cB^+(S)$, etc.) and
all the considered polyhedral cones ($\Hreg(T)$, $\Hreg^+(T)$, $C(T)$, etc.) 
are invariant under this action.
This action can be canceled by imposing the condition that all the functions identically vanish
on some fixed 2-face. Then the dimension of all the considered vector spaces and polyhedral cones reduces by $3$.

This reduction, together with the modification from Section~\ref{sect.unif},
was applied in the preliminary implementation for $m=3$ mentioned in the introduction
(we do not know if it had any positive impact). Namely, instead of the cones $C(T)$,
we recursively computed the cones $C_0(T) = C^+(T)\cap\cB_0(S)$, where
%intersections $C_0(T)$ of the cones $C^+(T)$ with the subspace
$$
     \cB_0(S)=\{u\in\cB^+(S)\mid u(p)=u(q)=u(e)=0\}
$$
and $e=[p,q]\in E^+$ is the edge which crosses the vertical line $x=3/2$.
%i.e., the elements of $C_0^+(T)$ are the images of $T$-regular functions $h$ such

%%%%%%%%%%%%%%%%%%%%%%%%%%%%%%%%%%%%%%%%%%%%%%%%%%%%%%%%%%%%%%%
%%%%%%%%%%%%%%%%%%%%%%%%%%%%%%%%%%%%%%%%%%%%%%%%%%%%%%%%%%%%%%%

\subsubsection{}
Let us consider in detail the following example of the tile attachment.
Let $m=3$ and let $S$ be an admissible shape whose upper boundary is
the polygonal line $[p_0,p_1,p_2,p_3]=[(0,a),(1,b),(2,c),(3,d)]$. Let $Q$ be the \hbox{$S$-maximal} tile of area 2 such that
$$
   \ub(S') = [p_0,p'_1,p_2,p_3],\qquad S'=S\setminus Q, \qquad p'_1=(1,b'), \qquad b'=b-1.
$$
Let $C'_0=C'\cap\cB_0(S')$ be a relatively open polyhedral cone in $\cB_0(S')$,
which was computed in previous steps of the algorithm. Thus $C'_0=C'\cap\cB_0(S')$, where
$C'=C^+(T')$ for some regular triangulation $T'$ of $S'$
(hopefully, $C'$ coincides with the cones coming from many other triangulations of $S'$).
We are going to
compute the cone $C_0\subset\cB_0(S)$  associated with the triangulation $T$ of $S$ whose restriction to $S'$ is $T'$,
i.e., $C_0$ is the analogue of $\rho_{Q,S}(C')$ (see Section~\ref{sect.C(T)}).

We chose coordinate system in $\cB_0(S')$ so that the coordinates of $u\in\cB_0(S')$ are
\begin{equation}\label{eq.coord1}
%
%    s'_1=u(p_0), \qquad s'_2=u(p_3), \qquad t'_i=u(e_i), \qquad e_1=[p_0,p'_1],\quad e_2=[p_2,p_3]
    s'_1=u(p_0), \qquad s'_2=u(p_3), \qquad t'_1=u([p_0,p'_1]), \qquad t'_2=u([p_2,p_3])
\end{equation}
(recall that $u(p_1')=u(p_2)=u([p_1',p_2])=0$).
Suppose that $C'_0$ is given by constraints
\begin{equation}\label{eq1}
    L'_i(s'_1,s'_2,t'_1,t'_2)=0\quad(i\in I_0),\qquad
    L'_i(s'_1,s'_2,t'_1,t'_2)>0\quad(i\in I_1).
\end{equation}
The preimage of $C'_0$ in $\cB^+(S,Q)$ under $\pi_{S,Q}^+$ (denote it by $\wt C'_0$) 
is given by the same equations but in the five-dimensional space
$$
      \cB'_0(S,Q)=\{u\in\cB^+(S,Q)\mid u(p_1)=u(p_2)=u([p_1,p_2])=0\}
$$
with an additional coordinate $w'$ corresponding to $u(p_1)$ for $u\in\cB^+(S,Q)$.

Let $l_*$ be the action of $l\in G$
which maps $\cB'_0(S,Q)$ to the subspace
$$
   \cB_0(S,Q) = \{u\in\cB^+(S,Q)\mid u(p_1)=u(p_2)=u(p'_1)=0\}
$$
with the coordinate system such that the coordinates of $u$ are $(s_1,s_2,t_2,z,w)$,
where 
$$
  s_1=u(p_0),\quad s_2=u(p_3),\quad z=u([p_0,p'_1]), \quad w=u([p'_1,p_2]),\quad t_2=u([p_2,p_3]).
$$
In these coordinates,
the mapping $l_*^{-1}$ reads $(s_1,\dots,w)\mapsto(s'_1,\dots,w')$ with $w'=-w$ and
\begin{equation}\label{eq.chvar}
\begin{split}
   s'_1=s_1-(a-2b'+c)w,\qquad &  t'_1=z-w,                 \\
   s'_2=s_2-(b'-2c+d)w,\qquad &  t'_2=t_2-w.
\end{split}
\end{equation}
Hence $\wt C_0=l_*(\wt C'_0)$ is given by the constraints
\begin{equation}\label{eq2}
    \wt L_i(s_1,s_2,t_2,z,w)=0\quad(i\in I_0),\qquad
    \wt L_i(s_1,s_2,t_2,z,w)>0\quad(i\in I_1)
\end{equation}
obtained from \eqref{eq1} by the substitution \eqref{eq.chvar}.
The intersection $\wt C_0\cap\Breg^+(S,Q)$ is given by \eqref{eq2} and Conditions (I)--(IV) from
Section~\ref{sect.C(T)}, which read
\begin{alignat}{2}
& z < 0,             &  &\qquad\text{(I) for $e=[p_0,p_1]$, $e'=[p_0,p'_1]$,} \label{eq2.I.1}\\ %% (2)
& w < 0,             &  &\qquad\text{(I) for $e=[p_1,p_2]$, $e'=[p'_1,p_2]$,} \label{eq2.I.2}\\ %% (1)
& s_1 > 0,           &  &\qquad\text{(II),                                  } \label{eq2.II} \\ %% (4)
& s_2 > (b-2c+d) w,  &  &\qquad\text{(III) for $e=[p_1,p_2],\ p=p_3,\ q=p_2$,}\label{eq2.III}\\ %% (6)
& s_2 > 0,           &  &\qquad\text{(IV)  for $e=[p_2,p_3],\ p=p_1$,        }\label{eq2.IV}    %% (3)
\end{alignat}
where the last two inequalities are needed only if the visibility condition $b+d>2c$ is satisfied
(but otherwise they are also allowed).
Choose coordinates $s_1,s_2,t_1,t_2$ in $\cB_0(S)$ as in \eqref{eq.coord1} but with all the primes removed.
The mapping $\pi_{S,Q}^+$ (see \eqref{eq.piSQ}) maps $\cB_0(S,Q)$ onto the hyperplane $t_1=0$ in $\cB_0(S)$.
Its restriction to $\cB_0(S,Q)$ is $(s_1,s_2,t_2,z,w)\mapsto(s_1,s_2,0,t_2)$.

We conclude that the defining equations and inequalities for the cone $C_0$
are $t_1=0$ and the result of elimination of 
$z$ and $w$ from the system %of equations and inequalities 
\eqref{eq2}--\eqref{eq2.IV}.

%%%%%%%%%%%%%%%%%%%%%%%%%%%%%%%%%%%%%%%%%%%%%%%%%%%%%%%%%%%%%%%
%%%%%%%%%%%%%%%%%%%%%%%%%%%%%%%%%%%%%%%%%%%%%%%%%%%%%%%%%%%%%%%

\subsubsection{}
We expressed $C_0$ via $C'_0$ for one choice of the sets of $x$-coordinates
of $\ub(S)\cap\Z^2$ and $\ub(Q)\cap\Z^2$. % are $\{0,1,2,3\}$ and $\{0,1,2\}$ respectively.
For all (up to symmetry) other cases, the computation is similar and the results are
presented in Table~2. %in the following notation. 
In this table, $(0,a),(1,b),(2,c),(3,d)$ are integral points on $\ub(S)\cup\ub(S')$
(on $\ub(S)$ if ambiguous). 
The coordinates % $s^{(\prime)}_i$, $t^{(\prime)}_i$ 
on $\cB_0(S')$ and $\cB_0(S)$ are as above but
if the leftmost or rightmost edge crosses the line $x=2/3$, both corresponding coordinates are undefined
(the dimension drops by $2$). The variables $z$ and $w$ are eliminated at the last step.
Notice that $\dim\cB_0(S)=0$ if $\ub(S)$ has a single edge.

\vbox{
\vskip10pt
\small
\centerline{
\vbox{\offinterlineskip
\def\h {height2pt&\omit&&\omit&&\omit&\cr}
\def\q{\quad\;}
\def\ig#1{\lower 1pt\hbox{\includegraphics[width=12mm]{#1}}}
\hrule
\halign{&\vrule#&\strut\;\;\hfil#\hfil\,\;\cr
\h\h
&  && Substitution in old constraints
                   && New constraints  &\cr\h\h
 \noalign{\hrule}\h\h
%& \ig{tr1.eps}
& \hbox to 12mm{\vbox{\noindent
  {\lower 1pt\hbox{\includegraphics[width=12mm]{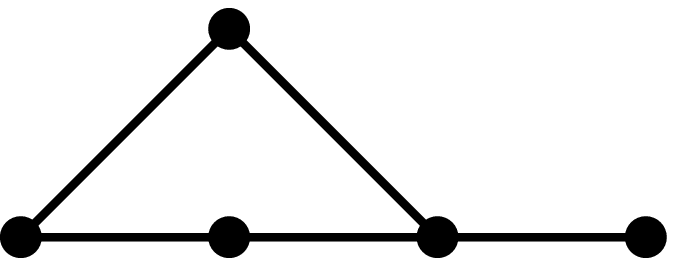}}}
  \vskip 4pt}} 
                 && \hbox to 15mm{\vbox{\noindent\ 
                     see \eqref{eq.chvar}\vskip 5pt}} 
                                                      && \hbox to 58mm{\vbox{%\noindent
                                                         % see  \vskip 2pt}} &\cr\h
                                                          $s_1,s_2>0$, \ $s_2>(b-2c+d)w$, \vskip 3pt%\noindent
                                                          $z,w<0$, \ $t_1=0$ \ (see \eqref{eq2.I.1}--\eqref{eq2.IV})
                                                           }} &\cr\h
 \noalign{\hrule}\h\h
& \hbox to 12mm{\vbox{\noindent
%  \ig{tr0.eps}
  {\lower 1pt\hbox{\includegraphics[width=12mm]{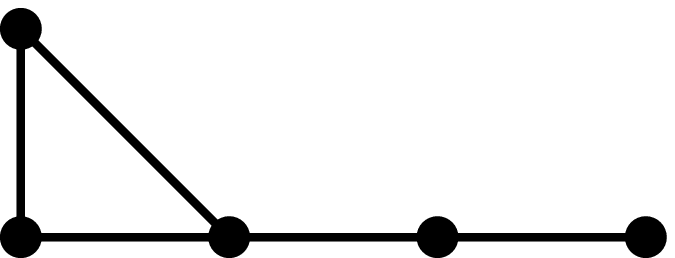}}}
  \vskip 14pt}} 
               && \hbox to 32mm{\vbox{\noindent
                  $s'_1=s_1-t_1$, \ $s'_2=s_2$,
                  \vskip 3pt $t'_1=z$, \ \ $t'_2=t_2$
                  \par\vskip 10pt}}                     && \hbox to 51mm{\vbox{\noindent
                                                          $s_1>0$, \ $t_1>z$, \ $s_1 > (a-2b+c)t_1$,
                                                          \vskip 3pt\;
                                                          $s_1+2s_2 > (a-3c+2d)t_2$,
                                                          \vskip 3pt\;
                                                          $2s_1+s_2 > (2a-3b+d)t_1$
                                                          }} &\cr\h
 \noalign{\hrule}\h\h
%& \ig{tr0g.eps}
& {\lower 1pt\hbox{\includegraphics[width=12mm]{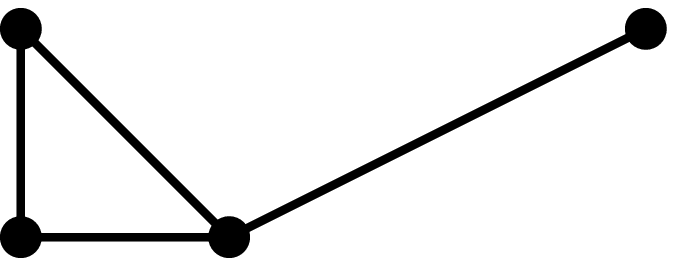}}}
               && \hbox to 30mm{\vbox{\noindent
                   $s'_1=s_1-t_1$, \ $t'_1=z$
                   \vskip 2pt}}
                                                       && \hbox to 52mm{\vbox{\noindent
                                                          $s_1>0$, \ $t_1>z$, \ $2s_1 > (2a-3b+d)t_1$
                                                          \vskip 2pt}} &\cr\h
 \noalign{\hrule}\h\h
%& \ig{tr13d.eps}
& \hbox to 12mm{\vbox{\noindent
  {\lower 0pt\hbox{\includegraphics[width=12mm]{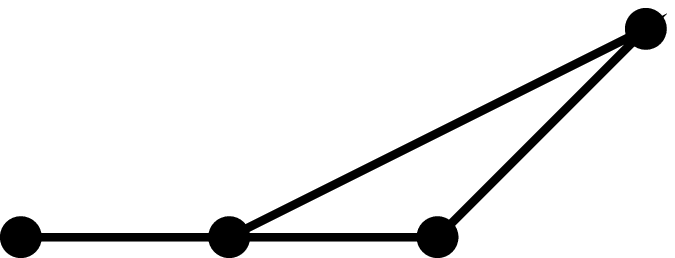}}}
  \vskip 4pt}} 
               && \hbox to 48mm{\vbox{\noindent\;
                   $s'_1=s_1+(a-2b+c)z$, \ $s'_2=z$, \vskip 3pt
                   \quad\; $t'_1=t_1+z$, \ \ $t'_2=w$ }}
                                                       && \hbox to 10mm{\vbox{\noindent
                                                          $s_1 > 0$ \vskip 3pt
                                                          \vskip 8pt}} &\cr\h
 \noalign{\hrule}\h\h
%& \ig{tr13u.eps}
& \hbox to 12mm{\vbox{\noindent
  {\lower 1pt\hbox{\includegraphics[width=12mm]{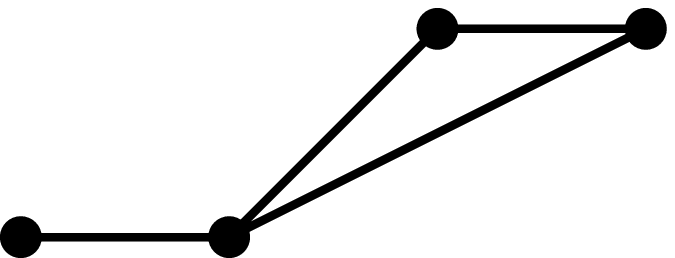}}}
  \vskip 4pt}} 
               && \hbox to 40mm{\vbox{\noindent\;\,
                   $s'_1=s_1+(2a-3b+d)z$, \vskip 3pt 
                   \qquad $t'_1=t_1+2z$ }}
                                                       && \hbox to 48mm{\vbox{\noindent
                                                          $z>0$, \ $s_1>0$, \ $s_1>(a-2b+c)t_1$ \vskip 3pt
                                                          \qquad\quad\; $s_2=t_2=0$ }} &\cr\h
 \noalign{\hrule}\h\h
%& \ig{tr03d.eps}
& {\lower 1pt\hbox{\includegraphics[width=12mm]{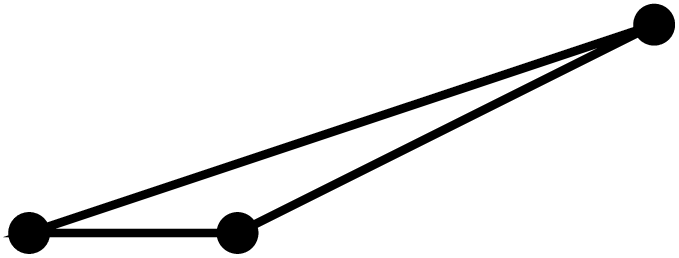}}}
               && \hbox to 25mm{\vbox{\noindent
                   $s'_1=z$, \ $t'_1=w$
                   \vskip 2pt}}
                                                       && \hbox to 10pt{\vbox{\noindent
                                                          $-\!\!-$ \vskip 2pt}} &\cr\h
 \noalign{\hrule}\h\h
%& \ig{tr03u.eps}
& {\lower 1pt\hbox{\includegraphics[width=12mm]{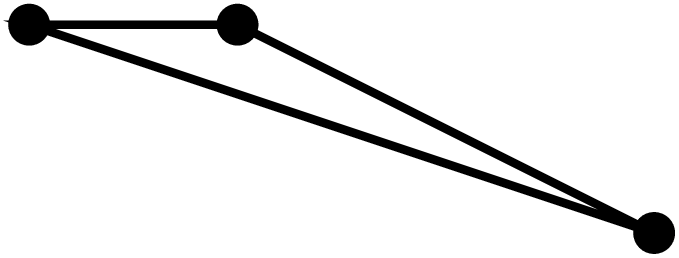}}}
               && \hbox to 12pt{\vbox{\noindent
                   $-\!\!-$
                   \vskip 2pt}}
                                                       && \hbox to 15mm{\vbox{\noindent
                                                          $s_1=t_1=0$ \vskip 2pt}} &\cr\h
\noalign{\hrule}
}}
}% end of centerline
\smallskip
\centerline{{\sc Table 2.}}
} % end of vbox

%%%%%%%%%%%%%%%%%%%%%%%%%%%%%%%%%%%%%%%%%%%%%%%%%%%%%%%%%%%%%%%
%%%%%%%%%%%%%%%%%%%%%%%%%%%%%%%%%%%%%%%%%%%%%%%%%%%%%%%%%%%%%%%
%%%%%%%%%%%%%%%%%%%%%%%%%%%%%%%%%%%%%%%%%%%%%%%%%%%%%%%%%%%%%%%
%%%%%%%%%%%%%%%%%%%%%%%%%%%%%%%%%%%%%%%%%%%%%%%%%%%%%%%%%%%%%%%
%%%%%%%%%%%%%%%%%%%%%%%%%%%%%%%%%%%%%%%%%%%%%%%%%%%%%%%%%%%%%%%
%%%%%%%%%%%%%%%%%%%%%%%%%%%%%%%%%%%%%%%%%%%%%%%%%%%%%%%%%%%%%%%
%%%%%%%%%%%%%%%%%%%%%%%%%%%%%%%%%%%%%%%%%%%%%%%%%%%%%%%%%%%%%%%
%%%%%%%%%%%%%%%%%%%%%%%%%%%%%%%%%%%%%%%%%%%%%%%%%%%%%%%%%%%%%%%
%%%%%%%%%%%%%%%%%%%%%%%%%%%%%%%%%%%%%%%%%%%%%%%%%%%%%%%%%%%%%%%
%%%%%%%%%%%%%%%%%%%%%%%%%%%%%%%%%%%%%%%%%%%%%%%%%%%%%%%%%%%%%%%
%%%%%%%%%%%%%%%%%%%%%%%%%%%%%%%%%%%%%%%%%%%%%%%%%%%%%%%%%%%%%%%

\end{document}